\documentclass[11pt]{amsart}
\usepackage{amsfonts, amsmath, amssymb, color}
\usepackage{etex}   
\usepackage{amsthm}
\usepackage{booktabs}
\usepackage{hhline}
\usepackage{lipsum}
\usepackage{lscape}
\usepackage{subfig}
\usepackage{textcomp}
\usepackage{tikz}
\usetikzlibrary{decorations.pathmorphing,shapes,arrows,positioning}
\usepackage[all]{xy}
\usepackage{xcolor}
\usepackage{young}
\usepackage{youngtab}
\usepackage{ytableau}
\usepackage{hyperref}
\hypersetup{colorlinks,linkcolor=blue,urlcolor=cyan,citecolor=blue}
\usepackage{tikz}
\usetikzlibrary{arrows.meta}

\allowdisplaybreaks[4]
\theoremstyle{plain}
\newtheorem{thm}{Theorem}[section]
\newtheorem{lem}[thm]{Lemma}
\newtheorem{prop}[thm]{Proposition}
\newtheorem{cor}[thm]{Corollary}
\newtheorem{rem}[thm]{Remark}

\theoremstyle{definition}

\newcommand{\la}{\lambda}

\newcommand{\bl}{\boldsymbol{\lambda}}
\newcommand{\bmu}{\boldsymbol{\mu}}
\newcommand{\bnu}{\boldsymbol{\nu}}
\newcommand{\tbl}{\tilde{\boldsymbol{\lambda}}}
\newcommand{\tmu}{\tilde{\boldsymbol{\mu}}}
\newcommand{\tnu}{\tilde{\boldsymbol{\nu}}}

\numberwithin{equation}{section} \errorcontextlines=0

\newcommand{\GL}{\mathrm{GL}}
\newcommand{\f}{\mathbb{F}}
\newcommand{\ch}{\mathrm{ch}}
\newcommand{\Uch}{\mathrm{Uch}}
\newcommand{\Irr}{\mathrm{Irr}}
\newcommand{\Ind}{\mathrm{Ind}}
\newcommand{\bz}{\boldsymbol{z}}
\newcommand{\bw}{\boldsymbol{w}}
\newcommand{\su}{\mathrm{supp}}

\makeatletter
\renewcommand\subsection{\@startsection{subsection}{2}{\z@}%
  {1.5ex plus .5ex minus .2ex}%
  {0.8ex plus .2ex}%
  {\normalfont\bfseries}}
\makeatother

\begin{document}
\title{Cuspidal and Unipotent Characters of $\GL_n(\mathbb F_q)$}
\author{Naihuan Jing}
\address{Department of Mathematics, North Carolina State University, Raleigh, NC 27695, USA}
\email{jing@ncsu.edu}
\author[Yu Wu]{Yu Wu\textsuperscript{*}}
\thanks{\textsuperscript{*}Corresponding author: Yu Wu.}
\address{Shenzhen International Center for Mathematics, Southern University of Science and Technology, Shenzhen, Guangdong 518055, China}
\email{wuy9@sustech.edu.cn}
\subjclass[2010]{Primary: 20C33, 17B69; Secondary: 05E10}\keywords{Finite general linear groups, Irreducible characters, Vertex operators, Hall-Littlewood functions, Schur functions, Harish-Chandra restriction}
\thanks{The paper is partially supported by
NSFC grant No. 12171303.}

\maketitle
\begin{abstract}
In this paper, we study cuspidal and unipotent characters of the general linear group $\GL_n(\f_q)$ using vertex operators. We obtain an explicit character value formula for cuspidal characters. For unipotent characters, we derive a general coefficient formula and a Murnaghan-Nakayama type iterative formula. 
Finally, we derive a multiplicity-free branching rule for Harish-Chandra restriction and iterate it to construct a branching basis of the fixed space $V^U$. 
\end{abstract}

\section{Introduction}

The representation theory of finite groups of Lie type is a central subject in modern representation theory, with profound connections to algebraic combinatorics, number theory, and algebraic geometry. Among these groups, the finite general linear group $\GL_n(\f_q)$ provides one of the most explicit and instructive families. In the landmark work \cite{jaG}, Green determined all irreducible complex characters of $\GL_n(\f_q)$, giving both their parametrization and  explicit character formulas through a remarkable connection with symmetric functions and Hall algebras. Spring and Zelevinsky \cite{SZ,Ze} subsequently recast Green's theory in the language of Hopf algebras, thereby giving a conceptual description of parabolic induction and the structure of irreducible representations.

Among the irreducible characters of $\GL_n(\f_q)$, cuspidal characters occupy a prominent position. They are precisely those which do not occur through parabolic induction from proper Levi subgroups, and hence serve as the basic constituents in Harish-Chandra theory. Green described these characters in terms of regular multiplicative characters of $\f_{q^n}^\times$, modulo the Frobenius action, while Zelevinsky's Hopf algebraic formulation identifies cuspidal representations with the  primitive elements underlying the representation ring. This viewpoint also has a natural analogue over non-Archimedean local fields, where supercuspidal representations replace cuspidal representations. For $\GL_n$ over a $p$-adic field, Howe \cite{Howe} gave explicit constructions of tamely ramified supercuspidal representations, while Bushnell and Kutzko developed the theory of simple types and a systematic description of the admissible dual. Moy and Prasad \cite{MP1,MP2} later introduced the depth filtration and minimal K-types for reductive $p$-adic groups, providing a general structure in which  supercuspidal representations can be studied. 

Unipotent characters form another distinguished class of irreducible characters of finite reductive groups. For $\GL_n(\f_q)$, they are parametrized by partitions of $n$, reflecting the representation theory of the Weyl group of type $A_{n-1}$. They are all belong to the principal series in the Harish-Chandra theory and are closely related to the Iwahori-Hecke algebra of type $A$.
A geometric approach to these characters emerged from the work of  Deligne and Lusztig \cite{DL}, who constructed representations of finite reductive groups using the $\ell$-adic cohomology of algebraic varieties. 
Shoji \cite{Sho1,Sho2} made substantial contributions to their explicit determination and to the computation of Green functions for finite classical groups. These achievements provide much of the structural and computational background for the study of unipotent characters.

For $G_n=\GL_n(\f_q)$, the irreducible characters are partitioned into Lusztig series \cite{L,L1}:
\begin{align*}
\Irr(G_n)=\bigsqcup_{s}\mathcal E(G_n,s),
\end{align*}
where $s$ ranges over the semisimple conjugacy classes of the dual group $G_n^*\cong\GL_n(\f_q)$ in the sense of root data. 
The Lusztig series $\mathcal E(G_n,s)$ is in bijection with $\mathrm{Uch}(C_{G_n^*}(s))$, the set of all unipotent characters of the corresponding centralizer. In particular, $\mathcal E(G_n,1)=\mathrm{Uch}(G_n)$. These semisimple centralizers are themselves products of general linear groups over finite field extensions. More precisely, if the characteristic polynomial of $s$ is $\prod_ff(X)^{m_f}$, where $f\neq X$ ranges over its distinct monic irreducible factors and $d_f=\deg f$, then 
\[
C_{G_n^*}(s)\cong \prod_{f\in\Phi}\GL_{m_f}(\f_{q^{d_f}}), \quad\sum_fd_fm_f=n.
\]
Consequently, once the semisimple parameters are specified, the determination of all irreducible characters of $G_n$ reduces to that of unipotent characters of general linear groups over finite field extensions.  This reduction motivates our computation of unipotent character values on arbitrary conjugacy classes.

The classical Gelfand--Tsetlin construction uses successive multiplicity-free restrictions along the chain
$\mathfrak{gl}_1\subset\cdots\subset\mathfrak{gl}_n$ to obtain bases of finite-dimensional irreducible modules \cite{GT}. A closely related example comes from the symmetric groups: along the chain $S_1\subset\cdots\subset S_n$, each restriction step removes one box from a Young diagram, and complete paths are indexed by standard Young tableaux. Okounkov and Vershik developed this approach using the Gelfand--Tsetlin algebra and the Young--Jucys--Murphy elements \cite{OV}. Ram constructed seminormal representations for Weyl groups and Iwahori--Hecke algebras, including those of type $A$ \cite{Ram}. We apply this branching viewpoint to $\GL_n(\f_q)$ using Harish--Chandra restriction along a chain of standard Levi subgroups. Under the characteristic map, we obtain a multiplicity-free branching rule by removing a box of minimum weight from the colored partition. Each step separates off the cuspidal factor associated with the color of the removed box. Iterating the rule gives a direct sum decomposition of the terminal fixed space $V^U$ into irreducible Levi submodules indexed by branching paths. Paths with isomorphic terminal constituents determine distinct lines in the same multiplicity space. The branching paths give bases of the multiplicity spaces and also a bais of the invariant space $V^U$. In the unipotent case, this basis is indexed by standard Young tableaux.

We intend to do this by the recently developed vertex algebraic method to irreducible characters of classical groups. 
Vertex operators have long been used in the representation theory of affine Lie algebras and in the theory of symmetric functions. The first-named author \cite{Jing2} constructed a vertex operator realization of Hall-Littlewood functions, providing an operator theoretic interpretation of several classical identities and transition coefficients. More recently, vertex operator methods have been applied to Kostka-Foulkes polynomials \cite{BJ}, Green polynomials \cite{JL} and to the character theory of $\GL_n(\f_q)$ \cite{JW,JW2}, leading to explicit and recursive formulas for character values.

The present work is built on the framework developed in our previous article \cite{JW}. Our approach relies on the characteristic map and the vertex operator relations established there. In particular, we investigate cuspidal and unipotent characters and derive explicit and recursive formulas for their character values.

The paper is organized as follows. In Section 2, we recall the parametrization of conjugacy classes and irreducible characters, together with the necessary background on symmetric functions, the characteristic map, and vertex operators. Section 3 is devoted to cuspidal characters, where we construct their vertex operator realization (Theorem \ref{cus}) and then give character value formulas (Theorem \ref{T:irred}). In Section 4, we turn to unipotent characters. After developing the corresponding vertex operator realization (Proposition \ref{Uni}), we derive a general coefficient formula for their character values. As applications, we obtain formulas for the Steinberg character (Proposition \ref{n}), the trivial character(Proposition \ref{1}), and the two-row case(Proposition \ref{two row}), as well as a vanishing criterion (Corollary \ref{vanish}). The section concludes with a Murnaghan-Nakayama type recursive formula (Theorem \ref{MN}) for general unipotent character values. In Section 5, we establish a multiplcity-free branching rlue for Harish-Chandra restriction (Theorem \ref{branching}) and use it to construct branching path bases for the resulting spaces of unipotent invariants (Theorem \ref{GT}).

\bigskip

\section{Preliminaries}

Throughout this paper, let $q$ be a prime power and let 
$
 G_n=\GL_n(\f_q)
$.
We follow the notation and the vertex operator realization of the character theory of $G_n$ developed in \cite{JW,JW2}. In particular, we use two families of symmetric functions indexed by Frobenius orbits: the Schur functions associated with irreducible characters and the Hall-Littlewood functions associated with conjugacy classes. We briefly recall the notation and results that will be needed in the sequel.

\subsection{Colored partitions and Frobenius orbits}

Let $\overline{\mathbb F}_q$ be the algebraic closure of $\mathbb F_q$, and let $F:x\longmapsto x^q$ be the Frobenius automorphism. For $n\geq1$, we denote $M_n=F_{q^n}^\times$ and $M_n^*=\mathrm{Hom}(M_n,\mathbb C^\times)$. We take the direct limits $M=\overline{\mathbb F}_q^\times$ and $M^*=\varinjlim_n M_n^*$ with respect to the natural inclusions of the $M_n$ and the embeddings of the $M_n^*$ induced by the norm maps, respectively. Let $\Phi$ be the set of $F$-orbits in $M$, identified with the monic irreducible polynomials over $\mathbb F_q$ other than $t$, and let $\Phi^*$ be the set of Frobenius orbits in $M^*$, where $(F\xi)(x)=\xi(x^q)$. We write $|x|$ for the size of an orbit $x$. If $\phi\in\Phi^*$ and $|\phi|\mid n$, a representative $\xi\in\phi$ is viewed as a character in $M_n^*$.

Let $\mathcal P$ denote the sets of partitions, including the empty partition $\varnothing$. For $\mathcal X=\Phi$ or $\Phi^*$, an $\mathcal X$-colored partition is a partition-valued function $\bl:\mathcal X\longrightarrow\mathcal P$, or equivalently, a sequence of partitions indexed by $\mathcal X$. Its weight and support are
\begin{equation}
\|\bl\|=\sum_{x\in\mathcal X}|x||\bl(x)|, \qquad\mathrm{supp}(\bl)=\{x\in\mathcal X\mid \bl(x)\neq\varnothing\}
\end{equation}

For $n\geq0$, we define
\begin{align}
\mathcal P_n^{\mathcal X}=\left\{\bl:\mathcal X\to\mathcal P \mid \|\bl\|=n\right\}, \quad \mathcal P^{\mathcal X}=\bigcup_{n\geq0}\mathcal P_n^{\mathcal X}.
\end{align}
For ordinary partitions, let $l(\la)$ be the length, let $m_i(\la)$ be the multiplicity of the part $i$, and let $\la'$ be the conjugate partition. We use 
\begin{align}
    n(\la)=\sum_{i\geq1}(i-1)\la_i,\quad z_{\la}=\prod_{i\geq1}i^{m_i(\la)}m_i(\la)!,\qquad z_{\la}(t)=z_\lambda\prod_{i\geq1}(1-t^{\la_i})^{-1}
\end{align}
where the last product is over the positive parts. For a colored partition, let $n(\bl)=\sum_{x\in\mathcal X}|x|n(\bl(x))$. Write $\mu\subseteq\lambda$ for the inclusion of the Young diagrams. We use bold symbols $\bmu$ for $\Phi$-colored partitions and $\tbl$ for $\Phi^*$-colored partitions.  The following proposition summarizes the parameterizations of the conjugacy classes and irreducible characters of $G_n$ in terms of colored partitions.

\begin{prop}\cite{jaG,Mac,JW}
\begin{enumerate}
\item The conjugacy classes of $G_n$ are parametrized by the $\Phi$-colored partitions $\bmu\in\mathcal P_n^\Phi$. We denote by $c_{\bmu}$ the corresponding conjugacy class and by $\pi_{\bmu}$ its characteristic function.

\item The irreducible characters of $G_n$ are parametrized by the $\Phi^*$-colored partitions $\tbl\in\mathcal P_n^{\Phi^*}$. We denote by $\chi^{\tbl}$ the corresponding irreducible character.
\end{enumerate}
\end{prop}

\bigskip

\subsection{The Fock space and characteristic map}\label{Fock}

Let $R(G_n)$ denote the space of complex-valued class functions on $G_n$, equipped with the usual inner product (see for example \cite{Se})
\begin{align}
\langle u,v\rangle_{G_n}=\frac{1}{|G_n|}\sum_{g\in G_n}u(g)\overline{v(g)}, \qquad u, v\in R(G_n).
\end{align}
We introduce the infinite-dimensional graded space
\begin{align}
    R_G=\bigoplus_{n\geq 0}R(G_n)
\end{align}
which becomes an associative algebra under the multiplication $f\circ g=\Ind_{P_{(m,n)}}^{G_{m+n}}(f\otimes g)$ for $f\in R(G_m)$ and $g\in R(G_n)$, which $P_{(m,n)}$ is the standard parabolic subgroup of $G_{m+n}$ with Levi subgroup $G_m\times G_n$.

We next recall the Fock space realization of $R_G$ developed in \cite{JW}. For $\Phi^*$-realization, let $X_{i,\phi}(i\geq1,\phi\in\Phi^*)$  be independent variables and write $p_n(\phi)=p_n(X_{1,\phi},X_{2,\phi},\ldots)=\sum_{i}X_{i,\phi}^n$. For each $\phi\in\Phi^*$, define
\begin{equation}
\mathcal F_G=\bigotimes_{\phi\in\Phi^*}\Lambda_{\mathbb C}(\phi)=\bigotimes_{\phi\in\Phi^*}\mathbb C[p_n(\phi):n\geq1].
\end{equation}

The realization endows $\mathcal F_G$ with a level one irreducible representation of the Heisenberg Lie algebra spanned by the $p_n(\phi)$, together with the central element $C$, satisfying
\begin{align}\label{e:Heisenberg1}
[p_m(\phi), p_n(\phi')]=m\delta_{m, -n}\delta_{\phi, \phi'}C,
\end{align}
Accordingly, the power sum basis is orthogonal. If $\tbl,\tmu$ are $\Phi^*$-colored partitions, then
\begin{align}
    \langle p_{\bl},p_{\bmu} \rangle=z_{\bl}\delta_{\bl\bmu},\quad\mbox{where}\; p_{\bl}=\prod_{\phi\in\Phi^*}p_{\tbl(\phi)}(\phi),z_{\tbl}=\prod_{\phi\in\Phi^*}z_{\tbl(\phi)}.
\end{align}
For a fixed $\phi\in\Phi^*$ and $n>0$, the operator $p_n(\phi)$ acts on $\mathcal F_G$ by multiplication and has degree $n|\phi|$. Its adjoint operator is the differential operator $p_n^*(\phi)=n\dfrac{\partial}{\partial p_n(\phi)}$ which has degree $-n|\phi|$. Thus
\begin{align}
    \langle p_n(\phi)u,v\rangle=\langle u,p_n(\phi)^*v\rangle, \quad u,v\in\mathcal F_G.
\end{align}

We now introduce the Bernstein vertex operators as the following map $\mathcal{F}_G\to\mathcal{F}_G[[z,z^{-1}]]$:
\begin{align}\label{O:S}
S(\phi; z)&=\mbox{exp} \left( \sum\limits_{n\geqslant 1} \dfrac{1}{n}p_n(\phi)z^{n} \right) \mbox{exp} \left( -\sum \limits_{n\geqslant 1} \frac{\partial}{\partial p_n(\phi)}z^{-n} \right)=\sum_{n\in\mathbb Z}S_n(\phi)z^{n}.
\\\label{O:dual S}
S^*(\phi; z)&=\mbox{exp} \left(-\sum\limits_{n\geqslant 1} \dfrac{1}{n}p_n(\phi)z^{n} \right) \mbox{exp} \left(\sum \limits_{n\geqslant 1} \frac{\partial}{\partial p_n(\phi)}z^{-n} \right)=\sum_{n\in\mathbb Z}S^*_n(\phi)z^{-n}.
\end{align}
The operators $S_n(\phi)\in\mathrm{End}(\mathcal F_G)$ give the usual Bernstein realization of Schur functions. It is known from \cite{Jing1,Jing3} that $S_{\tbl(\phi)}.1=S_{\tbl(\phi)}\cdots S_{\tbl(\phi)_l}.1=s_{\tbl(\phi)}(\phi)$ in the power sum $p_{\tbl(\phi)}(\phi)$, and $S_{-n}(\phi).1=\delta_{n,0}$ for $n\geq0$. Equivalently, if $\tbl$ is a $\Phi^*$-colored partition, then 
\begin{align}\label{Schur}
    S_{\tbl}.1=\prod_{\phi\in\Phi^*}s_{\tbl(\phi)}(\phi).
\end{align}
Moreover, for $\tbl,\tmu\in\mathcal P^{\Phi^*}$,
\begin{align}\label{def:inn}
    \langle S_{\tbl}.1,S_{\tmu}.1 \rangle=\delta_{\tbl,\tmu}.
\end{align}

\medskip

For each $f\in\Phi$, let $x$ be a root of $f$. We introduce the power-sums $p_n(f)$ by the Fourier transform
\begin{align}\label{linear1}
    p_n(f)=\dfrac{(-1)^{n|f|-1}}{q^{n|f|}-1}\sum_{\xi\in M^*_{n|f|}}\overline{\xi(x)}p_{n|f|/|\phi_\xi|}(\phi_\xi),
\end{align}
where $\phi_\xi\in\Phi^*$ denotes the orbit containing $\xi$. As usual, we set $p_r(\phi)=0$ whenever $r\notin\mathbb Z_{\geq0}$. The right side is independent of the chosen root $x$ of $f$. The inverse relation follows from the orthogonality relations for the characters of $M_n$. More precisely, if $\phi\in\Phi^*$ and $\xi\in\phi$ is fixed, then
\begin{align}\label{linear2}
    p_n(\phi)=(-1)^{n|\phi|-1}\sum_{x\in M_{n|\phi|}}\xi(x)p_{n|\phi|/|f|}(f_x)
\end{align}
    where $f_x$ is the orbit generated by $x$, $p_r(f)=0$ unless $r\in\mathbb Z_{\geq0}$. In particular, for the trivial orbit $\phi_1$, 
\begin{align}\label{org2}
    p_n(\phi_1)=(-1)^{n-1}\sum_{f\in\Phi_n}|f|p_{n/|f|}(f).
\end{align}
The scalar product on the $f$-power sums is given by the following relation.

\begin{prop}\cite[Proposition. 3.2]{JW}
    For  $f_1,f_2\in\Phi$,  one has
    \begin{align}
        \langle p_n(f_1),p_m(f_2) \rangle=\dfrac{n}{q^{n|f|}-1}\delta_{n,m}\delta_{f_1,f_2}.
    \end{align}
Consequently, for nonempty partitions $\la,\mu$,
    \begin{align}
         \langle p_{\la}(f),p_{\mu}(f')\rangle=z_{\la}(q^{-|f|})q^{-|\la||f|}\delta_{\la\mu}\delta_{f,f'}.
    \end{align}
\end{prop}

Since each $p_n(\phi)$ can be written as a linear combination of $p_n(f)$, the Fock space $\mathcal F_G$ may equivalently be expressed in terms of the $f$-variables:
\begin{align}\label{e:FG}
\mathcal{F}_G=\bigotimes_{f\in \Phi}\mathbb{C}[p_n(f):n\geqslant1]=\bigotimes_{f\in \Phi}\Lambda_{\mathbb C}(f),
\end{align}
where $\Lambda_{\mathbb C}(f)=\mathbb C[p_1(f), p_2(f), \ldots]\cong \Lambda_{\mathbb C}$.

The space $\mathcal F_G$ carries a second level one representation of the Heisenberg algebra associated with these generators. The commutation relation are
 \begin{align}\label{e:Heisenberg2}
[p_m(f), p_n(f')]=\frac{m}{q^{m|f|}-1}\delta_{m, -n}\delta_{f, f'}C. \qquad\quad (m>0)
\end{align}
where $C$ denotes the central element. For $n>0$, the action $p_n(f)$ acts on $\mathcal F_G$ by multiplication and has degree $n|f|$. Its adjoint is the differential operator $p_n^*(f)=\dfrac{n}{q^{n|f|}-1}\dfrac{\partial}{\partial p_n(f)}$ of degree $-n|f|$. Thus,
\begin{align}
  \langle p_n(f)u,v\rangle=\langle u,p_n^*(f)v \rangle, \quad u,v\in\mathcal{F}_G.
\end{align}

For each $f\in\Phi$, set $q_f=q^{|f|}$. We define the vertex operator $Q(f;z)$ and $Q^*(f;z)$ as the following product of exponential operators: $\mathcal F_G\to\mathcal F_G[[z,z^{-1}]]$\cite{Jing2,JW}:
\begin{align}\label{O:Q}
    Q(f; z)&=\mbox{exp} \left( \sum\limits_{n\geq 1} \dfrac{q^n_f-1}{n}p_n(f)z^{n} \right) \mbox{exp} \left( -\sum \limits_{n\geq 1} q^{-n}_f\frac{\partial}{\partial p_n(f)}z^{-n} \right)=\sum_{n\in\mathbb Z}Q_n(f)z^{n},\\\label{O:dual Q}
    Q^*(f;z)&=\mbox{exp}\left( -\sum\limits_{n\geq 1} \dfrac{1-q^{-n}_f}{n}p_n(f)z^{n} \right) \mbox{exp} \left( \sum \limits_{n\geq 1} \frac{\partial}{\partial p_n(f)}z^{-n} \right)=\sum_{n\in\mathbb Z}Q_n^*(f)z^{-n}.
\end{align}
The operators $Q_n(f),Q_n^*(f)\in\mathrm{End}(\mathcal F_G)$ are vertex operators realizing Hall-Littlewood functions defined first in \cite{Jing2}, where it was shown that $q^{-|\la||f|}Q_{\bmu(f)}.1=q^{-|\la||f|}Q_{\bmu(f)_1}\ldots Q_{\bmu(f)_l}.1=Q_{\bmu(f)}(f)$ in the $p_n(f)$, and $Q_{-n}(f).1=\delta_{n,0}$, $Q_n^*(f).1=\delta_{n,0}$ for $n\geq0$.

For a $\Phi$-colored partition $\bmu$, define
\begin{align}
    Q_{\bmu}.1=\prod_{f\in\Phi}Q_{\bmu(f)}(f).1
\end{align}
The corresponding dual operator $\{P_{\bmu}.1\}$ is given by
\begin{align}
    P_{\bmu}.1=q^{-\|\bmu\|}\prod_{f\in\Phi}b_{\bmu(f)}(q_f^{-1})^{-1}Q_{\bmu}.1, \quad\langle P_{\bl}.1,Q_{\bmu}.1 \rangle=\delta_{\bl,\bmu} 
\end{align}
where $b_{\la}(t)=\prod_{i\geq1}\prod_{j=1}^{m_i(\la)}(1-t^j)$.

\bigskip

\subsection{Character values}

We recall the characteristic map $\operatorname{ch}:R_G\longrightarrow\mathcal F_G$. 

\begin{prop}\cite{JW}\label{ch}
The characteristic map $\operatorname{ch}:R_G\longrightarrow\mathcal F_G$ is an isometric ring isomorphism determined by
\begin{align}
    \pi_{\bmu}\mapsto \prod_{f\in\Phi}q_f^{-n(\bmu(f))}P_{\bmu(f)}.1
\end{align}
In particular, 
$\ch(\chi^{\tbl})=S_{\tbl}.1$.
\end{prop}

In \cite{JW} the irreducibility of $\chi^{\tbl}$ was verified by computing its degree via vertex operators. Moreover, the corresponding character values admit the following vertex operator expression.

\begin{prop}\cite{JW}\label{c value}
    For any $\Phi^*$-colored partition $\tbl\in\Phi_n^{\Phi^*}$ and $\Phi$-colored partition $\bmu\in\mathcal P^\Phi_n$, the character value $\chi^{\tbl}_{\bmu}$ of $\GL_n(\f_q)$ at the conjugacy class $c_{\bmu}$ is given by the matrix coefficient of vertex operators:
    \begin{align}
\chi^{\tbl}_{\bmu}=\left\langle\prod_{\phi\in\Phi^*}S_{\tbl(\phi)}.1,\prod_{f\in\Phi}q_f^{n(\bmu(f))}Q_{\bmu(f)}.1 \right\rangle
    \end{align}
\end{prop}

\bigskip

\section{Cuspidal characters}

Recall that an irreducible character $\chi\in\Irr(G_n)$ is called \emph{cuspidal} if $\chi$ does not occur as an irreducible constituent of a character  parabolically induced from any proper Levi subgroup of $G_n$. We define the set 
\begin{align}
    \mathcal C=\{\chi^{\tilde{\bl}}\in\mathrm{Irr(G_n)}\mid\su(\tbl)=\{\phi\}, |\phi|=n\}.
\end{align}
We claim that $\mathcal C$  is precisely the set of all cuspidal characters of $G_n$.

\begin{prop}\label{exist}
    If $\chi\in\mathcal C$, then $\chi$ is a  cuspidal character.
\end{prop}
\begin{proof}
    Let $\chi=\chi^{(1)(\phi)}\in\mathcal C$ with $|\phi|=n$. Then 
    \begin{align}
        \ch(\chi)=s_1(\phi)=p_1(\phi).
    \end{align}
    Suppose that $n=n_1+\cdots+n_r$, with $r\geq2$ and $n_i>0$, and take $\chi_i\in\Irr(G_{n_i})$. By Proposition \ref{ch}, the multiplicity of $\chi$ in the corresponding Harish-Chandra induction is 
    \begin{align}
        \langle \chi_1\circ\cdots\circ\chi_r,\chi\rangle_{G_n}=\langle \ch(\chi_1)\cdots\ch(\chi_r),p_1(\phi)\rangle.
    \end{align}
    The multiplication and the orthogonality of the Schur basis imply that the coefficients of $p_1(\phi)$ are possible nonzero only if each $\ch(\chi_i)$ is supported on $\phi$. But every homogeneous element of positive degree in color $\phi$ has degree at least $|\phi|=n$, whereas $0<n_i<n$. The displayed inner product is therefore zero, proving the assertion.
\end{proof}

\begin{prop}\label{unique}
    Every cuspidal irreducible character of $G_n$ belongs to $\mathcal C$.
\end{prop}
\begin{proof}
    Let $\ch(\chi)=S_{\tbl}.1$ and suppose that $\chi$ is cuspidal. In particular, 
    \[
    \langle S_{\tbl}.1,ab \rangle=0\quad\mbox{for $a\in(\mathcal F_G)_{i}$, $b\in(\mathcal F_G)_{n-i}$},\quad 0<i<n.
    \]
    If $\su(\tbl)$ contains at least two colors, separate one Schur factor from the product \eqref{Schur}, writing $S_{\tbl}.1=ab$ with both factors of positive degree. Its inner product with $ab$ is $1$, a contradiction. If the support consists of one color $\phi$, write $\la=\tbl(\phi)$ and $k=|\la|$. For $k\geq2$, choose a partition $\mu$ obtained by removing a box from $\la$. The Pieri rule is 
    \begin{equation}\label{nearrow}
        s_{(1)}s_\mu=\sum_{\mu\nearrow\nu}s_\nu
    \end{equation}
    where $\mu\nearrow\nu$ means that $\nu/\mu$ is a singer box. Consequently $s_\lambda(\phi),s_{(1)}(\phi)s_\mu(\phi)=1$, again contradicting cuspidality. Hence $k=1$ and $|\phi|=n$.

\end{proof}

\begin{thm}\label{cus}
    The set $\mathcal C$ is exactly the set of cuspidal irreducible characters of $G_n$. In particular, the number of cuspidal irreducible characters of $G_n$ equals to the number of $F$-orbits of length $n$ in $\hat{\f}_{q^n}^\times$ , and hence is 
    \begin{align}
        \frac{1}{n}\sum_{d\mid n}\mu(\frac{n}{d})(q^d-1)
    \end{align}
    where $\mu:\mathbb Z_{>0}\to\{-1,0,1\}$ is the Möbius function defined by
    \begin{align}
        \mu(m)=\begin{cases}
            1, \quad\mbox{$m=1$,}\\
            (-1)^k,\quad\mbox{$m$ is a product of $k$ distinct primes,}\\
            0,\quad\mbox{$m$ has a square prime factor.}
        \end{cases}
    \end{align}
\end{thm}
\begin{proof}
    The equality $\mathcal C=\{\mbox{cuspidal irreducible characters of $G_n$}\}$ follows from Proposition \ref{exist} and \ref{unique}. For the counting formula, note that $|\hat{\f}_{q^n}^\times|=q^n-1$, and an $F$-orbit in $\hat{\f}_{q^n}^\times$ has length dividing $n$. By Möbius inversion, the number of elements lying in orbits of exact length $n$ is $\sum_{d\mid n}\mu(n/d)(q^d-1)$.  Dividing by $n$ yields the number of such orbits, as required. 
\end{proof}

We now compute the values of the cuspidal characters. We introduce the rational factor
\begin{equation}
    A_t(x)=\dfrac{1-x}{1-tx}=1+\sum_{r\geq1}(t^r-t^{r-1})x^r.
\end{equation}
We write ${:}Q(f;z)Q(f;w){:}$ for the product with all multiplication operators on the left and all differential
operators on the right. By \eqref{O:Q}, moving the differential part of $Q(f;z)$ past the multiplication part of $Q(f;w)$ gives the factor $A_t(w/z)$. Thus
\begin{align}\label{Q ordering}
    Q(f;z)Q(f;w)=A_t(w/z):Q(f;z)Q(f;w):.
\end{align}
Using the standard techniques of vertex operators, one has 
\begin{align}\label{p-Qf}
p_k^*(f)Q(f;w)=Q(f;w)p_k^*(f)+w^kQ(f;w)
\end{align}




\begin{lem}\label{coefficient}
    Let $\mu=(\mu_1,\ldots,\mu_\ell)\vdash k$ be a partition and let $t$ be an indeterminate. Then 
    \begin{align}\label{gen}
        [z_1^{\mu_1}\cdots z_l^{\mu_\ell}]\left[\left(\sum_{i=1}^\ell z_i^k\right)\prod_{1\leq i< j\leq \ell}A_t(z_j/z_i)\right]=t^{n(\mu)}\prod_{j=1}^{\ell-1}(1-t^{-j}).
    \end{align}
\end{lem}
\begin{proof}
    Every factor $A_t(z_j/z_i)$ with $i<j$ has a non-positive exponent of $z_1$. Since $\mu_1>0$, only the term $z_1^k$ in the sum can contribute. Hence we obtain
    \begin{align*}
         [z_1^{\mu_1}\cdots z_\ell^{\mu_\ell}]\left[\left(\sum_{i=1}^\ell z_i^k\right)\prod_{1\leq i< j\leq \ell}A_t(z_j/z_i)\right]=[z_1^{-(\mu_2+\cdots+\mu_\ell)}z_2^{\mu_2}\cdots z_\ell^{\mu_\ell}]\prod_{i<j}A_t(z_j/z_i).
    \end{align*}
    For positive integers $m_2,\ldots,m_\ell$, we define
    \begin{align}
        C_l(m_2,\ldots,m_\ell):= [z_1^{-(m_2+\cdots+m_\ell)}z_2^{m_2}\cdots z_\ell^{m_\ell}]\prod_{i<j}A_t(z_j/z_i).
    \end{align}
    We prove by induction on $\ell$. The case $\ell=1$ is immediate. Assume that the formula \eqref{gen} holds for $\ell-1$. Let $A_t(x)=\sum_{r\geq0}c_rx^r$, where $c_0=1$ and $c_r=t^r-t^{r-1}$ for $r\geq1$. Separating the factors involving $z_\ell$, we have
    \[
    \prod_{1\leq i<j\leq \ell}A_t(z_j/z_i)= \prod_{1\leq i<j\leq \ell-1}A_t(z_j/z_i)\left(\sum_{r_1,\ldots,r_{\ell-1}\geq0}\left(\prod_{i=1}^{\ell-1}c_{r_i}\right)z_\ell^{r_1+\cdots+r_{\ell-1}}\prod_{i=1}^{\ell-1}z_i^{-r_i}\right)
    \]
    To obtain the power $z_\ell^{m_\ell}$, we must have $\sum_{i=1}^{\ell-1}r_i=m_l$. For a fixed choice $r_1,\ldots,r_{\ell-1}$ satisfying this condition, the remaining coefficient is 
    \[
    [z_1^{-(m_2+\ldots+m_\ell)+r_1}z_2^{m_2+r_2}\cdots z_{\ell-1}^{m_{\ell-1}+r_{\ell-1}}]\prod_{1\leq i<j\leq \ell-1}A_t(z_j/z_i).
    \]
    Since $\sum_{i=2}^{\ell-1}(m_i+r_i)=(m_2+\ldots+m_\ell)-r_1$, this coefficient is precisely  $C_{\ell-1}(m_2+r_2,\ldots,m_{\ell-1}+r_{\ell-1})$. Hence, by the induction hypothesis,
    \begin{align}\label{CS}
         C_l(m_2,\ldots,m_\ell)=t^{\sum_{2=1}^{\ell-1}(i-1)m_i}\prod_{j=1}^{\ell-2}(1-t^{-j})S_{m_\ell}.
    \end{align}
    where 
    \[
    S_m=\sum_{r_1+\ldots+r_{\ell-1}=m,r_i\geq0}\left(\prod_{i=1}^{\ell-1}c_{r_i}\right)t^{\sum_{i=1}^{\ell-1}(i-1)r_i}
    \]
    Notice that 
    \[
    S_m=[x^m]\prod_{i=1}^{\ell-1}\left( \sum_{r\geq0}c_rt^{(i-1)r}x^r\right)=[x^m]\prod_{i=1}^{\ell-1}\dfrac{1-t^{i-1}x}{1-t^ix}=[x^m]\dfrac{1-x}{1-t^{\ell-1}x}
    \]
    Since $m>0$, we have
    \begin{align}\label{Sm}
        S_m=t^{(\ell-1)m}-t^{(\ell-1)(m-1)}=t^{(\ell-1)m}(1-t^{-(\ell-1)}).
    \end{align}
    Combining \eqref{CS}\eqref{Sm} and let $m_i=\mu_i$ for $2\leq i\leq \ell$,  we conclude
    \begin{align}
        C_l(\mu_2,\ldots,\mu_l)=t^{n(\mu)}\prod_{j=1}^{\ell-1}(1-t^{-j}).
    \end{align}
    This proves the lemma.
    
\end{proof}

\begin{lem}\label{inn p-Q}
  Let $\mu=(\mu_1,\ldots,\mu_\ell)\vdash k$. Then
  \begin{align}
      \langle p_k(f),Q_\mu(f).1 \rangle=q_f^{-n(\mu)}\prod_{i=1}^{\ell-1}(1-q_f^i).
  \end{align}
\end{lem}
\begin{proof}
    By the equation \eqref{Q ordering}, we have
    \begin{align}
        \langle1,Q(f;w_1)\cdots Q(f;w_\ell).1 \rangle=\prod_{1\leq i<j\leq \ell}A_{q_f^{-1}}(w_j/w_i).
    \end{align}
    Applying \eqref{p-Qf} successively and using $p_k^*(f).1=0$, we obtain
    \begin{align}
        p_k^*(f)Q(f;w_1)\cdots Q(f;w_\ell).1=\sum_{i=1}^\ell(w_i^k)Q(f;w_1)\cdots Q(f;w_\ell).1
    \end{align}
    Taking the inner product with $1$ gives
    \begin{align}
        \langle 1,p_k^*(f)Q(f;w_1)\cdots Q(f;w_\ell).1\rangle=\sum_{i=1}^\ell(w_i^k)\prod_{1\leq i<j\leq \ell}A_{q_f^{-1}}(w_j/w_i).
    \end{align}
    Comparing the coefficient of $w_1^{\mu_1}\cdots w_l^{\mu_l}$ on both sides, and applying Lemma \ref{coefficient} with $t=q_f^{-1}$, one has
    $$\langle p_k(f),Q_\mu(f).1 \rangle=q_f^{-n(\mu)}\prod_{i=1}^{\ell-1}(1-q_f^i).$$
\end{proof}

\begin{rem}
    The above inner product formula
    $$\langle p_k(f),Q_\mu(f).1 \rangle=q_f^{-n(\mu)}\prod_{i=1}^{\ell-1}(1-q_f^i)$$
    is closely related to the one-row Green polynomial $Q_{(k)}^{\mu}$, and can also be derived from the theory of Hall-Littlewood functions developed in Macdonald's book \cite[Ex. 1, p. 248]{Mac}. The classical derivation, however, involves symmetric function identities and combinatorial calculations. In contrast, our proof gives a direct operator theoretic derivation using the commutation relations, normal ordering, and coefficient extraction of the Hall-Littlewood vertex operators. In the work of the first author and Liu \cite{JL}, the Green polynomials $Q_{\la}^{(k)}$ were obtained by vertex operator method, while the dual case $Q_{(k)}^{\mu}$ was not treated. The above argument therefore complements their work by providing a vertex operator derivation of $Q_{(k)}^\mu$.
\end{rem}

\begin{thm}\label{T:irred}
Let $\phi\in\Phi^*$ with $|\phi|=n$, and let $\chi^{(1)(\phi)}$  be the corresponding cuspidal character  of $G_n$. For  $\bmu\in\mathcal P_n^{\Phi}$, the character value $\chi^{(1)(\phi)}_{\bmu}(c_{\bmu})$ is zero unless $\bmu$ is supported on a single polynomial $f\in\Phi$. More explicitly, if $\bmu$ is supported on $f$, set $\mu=\bmu(f)$. Then 
\begin{align}\label{e:char}
\chi^{(1)(\phi)}_{\bmu}
=(-1)^{n-1}\left(\sum_{i=1}^{|f|}\xi(x^{q^i})\right)\prod_{j=1}^{\ell(\mu)-1}(1-q_f^j).
\end{align}
where $\xi$ is an element of orbit $\phi$ and $x$ is a root of $f$ in $M_n$.
\end{thm}

\begin{proof}
By Proposition \ref{c value}, one has 
\begin{align*}
    \chi^{(1)(\phi)}_{\bmu}=\langle s_1(\phi),\prod_{f\in\Phi}q_f^{n(\bmu(f))}Q_{\bmu(f)}(f).1 \rangle
\end{align*}
By formula \eqref{linear2} and $s_1(\phi)=p_1(\phi)$  we have
\begin{align}\label{cupidal val}
\begin{split}
    \chi^{(1)(\phi)}_{\bmu}
    =(-1)^{n-1}\left\langle \sum_{x\in M_n}\xi(x)p_{n/|f_x|}(f_x),\prod_{f\in\Phi}q_f^{n(\mu)}Q_{\bmu(f)}(f).1 \right\rangle
\end{split}
\end{align}
By the orthogonality of different $f$-components of the Fock space, the above inner product vanishes unless $\bmu$ is supported on a single $f\in\Phi$. Suppose now that $\bmu$ is supported on a single $f$, and set $\mu=\bmu(f)$. Then \eqref{cupidal val} reduces to 
\begin{align}\label{value}
\chi_{\mu}^{(1)(\phi)}&=(-1)^{n-1}q_f^{n(\mu)}\left(\sum_{i=1}^{|f|}\xi(x^{q^i})\right)\langle p_k(f),Q_{\mu}(f).1\rangle
\end{align}
By the preceding Lemma \ref{inn p-Q}, one has
$$\chi^{(1)(\phi)}_{\bmu}
=(-1)^{n-1}\left(\sum_{i=1}^{|f|}\xi(x^{q^i})\right)\prod_{j=1}^{\ell(\mu)-1}(1-q_f^j).$$
This completes the proof.
\end{proof}

\bigskip

\section{Unipotent characters}

Recall that an irreducible character $\chi\in\Irr(G_n)$ is called
\emph{unipotent} if
\begin{equation}
    \left\langle R_T^{G_n}(1_T),\chi\right\rangle\neq 0
\end{equation}
for some $F$-stable maximal torus $T$ of $G_n$, where $R_T^{G_n}(1_T)$ denotes the corresponding Deligne--Lusztig character. Let $B=T\ltimes U$ be an $F$-stable Borel subgroup of $G_n$, where $T$ is an $F$-stable maximal torus and $U$ is the unipotent radical of $B$. Thus, $T$ is a maximally split torus. By \cite[Proposition~2.2.7 and Corollary~2.2.9]{GM}, we have
\begin{equation}\label{T-B,ind}
    R_T^{G_n}(1_T)=\Ind_B^{G_n}(1_B),
\end{equation}
where $1_T$ is regarded as a character of $B$ by inflation, and its inflation is precisely the trivial character $1_B$. The irreducible constituents of $R_T^{G_n}(1_T)$, with $T$ maximally split, are called \emph{unipotent principal series}. In general, they form only a subset of the unipotent characters. For $G_n=\GL_n(\f_q)$, however, all unipotent characters belong to unipotent principal series. Hence every unipotent character of $G_n$ occurs as an irreducible constituent of $R_T^{G_n}(1_T)$ for a maximal split torus $T$. Combining this fact with \eqref{T-B,ind}, we conclude that an irreducible character $\chi\in\Irr(G_n)$ is unipotent if and only if
\begin{equation}\label{ind B}
    \left\langle\Ind_B^{G_n}(1_B),\chi\right\rangle\neq 0.
\end{equation}

Let $\phi_1\in\Phi^*$ denote the orbit containing the trivial character of $\mathbb F_q^\times$. We now identify the unipotent characters in terms of the Green parametrization.

\begin{prop}\label{Uni}
The set of unipotent irreducible characters of $G_n$ is given by
\begin{equation}\label{Uch}
    \Uch(G_n)=\left\{\chi^{\tbl}\in\Irr(G_n)\mid\su(\tbl)=\phi_1\right\}.
\end{equation}
\end{prop}
\begin{proof}
    Let $B=T\ltimes U$ be an $F$-stable Borel subgroup of $G_n$, with $T$ maximally split. Notice that $T\cong G_1^n$ and $\phi_1$ corresponds to the trivial character of $G_1=\f_q^\times$, we have 
    \begin{align*}
        \ch(1_{G_1})=p_1(\phi_1)=s_{(1)}(\phi_1).
    \end{align*}
    Since $\ch$ is a ring isomorphism, it follows that 
    \begin{align*}
        \ch\left(\Ind_B^{G_n}(1_B)\right)=\ch\left(\Ind_{G_1^n}^{G_n}(1_{G_1}\times\cdots\times1_{G_1} )\right)=\ch(1_{G_1}\circ\cdots\circ1_{G_1})=\left(p_1(\phi_1)\right)^n
    \end{align*}
    Using the usual classical expansion
    \begin{align*}
        p_1^n=\sum_{\la\vdash n}f^{\la}s_\la,
    \end{align*}
    where $f^\lambda$ is the number of standard Young tableaux of shape $\la$,  we obtain
    \begin{equation}\label{1-B}
         \ch\left(\Ind_B^{G_n}(1_B)\right)=\sum_{\la\vdash n}f^{\la}s_\lambda(\phi_1).
    \end{equation}
    For each $\la\vdash n$, let $\tbl\in\Phi^*$ be supported only on $\phi_1$ such that $\tbl(\phi_1)=\la$. By \eqref{def:inn}, 
    \begin{align}
        \left\langle\Ind_B^{G_n}(1_B),\chi^{\tbl}\right\rangle=f^{\la}>0.
    \end{align}
    Moreover, \eqref{1-B} shows that no irreducible character whose corresponding colored partition has nonempty support outside $\phi_1$ can occur as a constituent of $\Ind_B^{G_n}(1_B)$. Hence the irreducible constituent of $\Ind_B^{G_n}(1_B)$ are precisely the characters $\chi^{\tbl}$ for which $\tbl$ is supported only on $\phi_1$. By \eqref{ind B}, these are exactly the unipotent irreducible characters of $G_n$. This proves the proposition.
\end{proof}

Having identified the unipotent irreducible characters of $G_n$, we now turn to the computation of their character values on arbitrary classes by means of vertex operators. By Proposition \ref{Uni}, the unipotent irreducible characters of $G_n$ are naturally parametrized by partitions $\la\vdash n$. Henceforth, unless otherwise specified, a partition $\la\vdash n$ will always be understood to label the corresponding unipotent character of $G_n$. For $f\in\Phi$,  we write $Q_n=Q_n(f)$ and $S_n=S_n(\phi_1)$ for simplicity, let
\begin{align}
    H(f;z)=\exp\left(\sum_{n\geq1}\dfrac{1}{n}p_n(f)z^n\right)=\sum_{s\geq0}h_s(f)z^s
\end{align}
where the polynomial $h_s(f)$ is the \emph{complete symmetric function} in the $f$-variables. Notice that $p_{n/|f|}=0$ if $|f|$ is not a division of $n$, by relation \eqref{org2},
\begin{align}\label{dualS-H}
\begin{split}
     S^*(\phi_1;z).1&=\exp\left(-\sum_{n\geq1}\dfrac{1}{n}p_n(\phi_1) z^n\right)  \\
    &=\exp\left(\sum_{n\geq1}\dfrac{(-1)^n}{n}\sum_{f\in\Phi_n}|f|p_{n/|f|}(f) z^n\right)\\
     &=\prod_{f\in\Phi}\exp\left(\sum_{n\geq1}\dfrac{1}{n}p_n(f)(-z)^{n|f|} \right)\\
   &=\prod_{f\in\Phi}H(f;(-z)^{|f|})
\end{split}
\end{align}

\begin{prop}\label{rel:dual S_Q}
    The vertex operators realizing the Hall-Littlewood functions colored by $f\in\Phi$ and the Schur functions colored by $\phi_1$ satisfy the following commutation relation: 
   \begin{align}\label{relation: dualS_Q}
    S^*(\phi_1;z)Q(f;w)\left(1-\dfrac{(-z)^{|f|}}{wq^{|f|}}\right)=Q(f;w)S^*(\phi_1;z)\left(1-\dfrac{w}{(-z)^{|f|}}\right).
    \end{align}

\end{prop}
\begin{proof}
By the definitions of the vertex operators, we have
    \begin{align*}
 \exp\left\{\left[\sum_{n\geq1}\frac{\partial}{\partial p_n(\phi_1)}z^{-n},\sum_{n\geq1}\dfrac{q^{n|f|-1}}{n}p_n(f)w^n\right] \right\}=1-\dfrac{w}{(-z)^{|f|}}
\end{align*}
Thus, we obtain 
\begin{align*}
    S^*(\phi_1;z)Q(f;w)&=:S^*(\phi_1;z)Q(f;w):\left(1-\dfrac{w}{(-z)^{|f|}}\right)\\
    Q(f;w)S^*(\phi_1;z)&=:S^*(\phi_1;z)Q(f;w):\left(1-\dfrac{(-z)^{|f|}}{wq^{|f|}}\right)
\end{align*}
It follows that
\begin{align*}
    S^*(\phi_1;z)Q(f;w)\left(1-\dfrac{(-z)^{|f|}}{wq^{|f|}}\right)=Q(f;w)S^*(\phi_1;z)\left(1-\dfrac{w}{(-z)^{|f|}}\right).
\end{align*}
\end{proof}

For a partition $\la=(\la_1,\ldots,\la_r)$, we write $\bmu(f)=(\bmu_1(f),\bmu_2(f),\ldots)$,
we also define $\bz^{\la}=z_1^{\la_1}z_2^{\la_2}\cdots z_r^{\la_r}$ for the corresponding variable $\bz=(z_1,\ldots,z_r)$. Similarly for $\bmu\in\mathcal P_n^{\Phi}$, we define $\ell_f=\ell(\bmu(f))$ and $\bw^{\bmu}=\prod_{f\in\Phi}\prod_{j=1}^{\ell(f)}w_{f,j}^{\bmu_j(f)}$.

\begin{prop}\label{all}
    Let $\la=(\la_1,\ldots,\la_r)\vdash n$ and $\bmu\in\mathcal P_n^{\Phi}$. Then 
    \begin{equation}
        \chi^{\lambda}_{\bmu}=\left(\prod_{f\in\Phi}q_f^{n(\bmu(f))}\right)\left[\bz^{\la}\bw^{\bmu}\right]\mathcal C(\bz;\bw),
    \end{equation}
    where 
    \begin{align*}
    \mathcal C(\bz;\bw)=\prod_{1\leq i<j\leq r}(1-z_j/z_i)\prod_{f\in\Phi}\prod_{1\leq i<j\leq \ell_f}A_{q_f^{-1}}(w_{f,j}/w_{f,i})\prod_{i=1}^r\prod_{f\in\Phi}\prod_{j=1}^{\ell_f}(1-(-z_i)^{|f|}w_{f,j}).
    \end{align*}
    Here the rational factors are expanded as formal power series in $w_{f,j}/w_{f,i}$.
\end{prop}
   \begin{proof}
     The first product in $\mathcal C(\bz;\bw)$ comes from the normal ordering of the Schur vertex operators, in fact
     \begin{align*}
         S(\phi_1;z_1)\cdots S(\phi_1;z_r)=\prod_{1\leq i<j\leq r}\left(1-\frac{z_j}{z_i}\right):S(\phi_1;z_1)S(\phi_1;z_2): ,
     \end{align*}
     the second from the Hall-Littlewood vertex operators in \eqref{Q ordering}, and the last from the mixed $S-Q$ contractions, indeed,
     \begin{align*}
       \langle S(\phi_1,z).1,Q(f;w).1\rangle&=\left\langle1,\exp\left\{\left[\sum_{n\geq1}\dfrac{\partial}{\partial p_n(\phi_1)}z^n,\sum_{m\geq1}\dfrac{q_f^n-1}{m}p_m(f)w^n \right]\right\} \right\rangle=1-(-z)^{|f|}w.
     \end{align*}
     Extracting the indicated coefficient gives $\langle s_\la,Q_{\bmu}\rangle$, and the result follows from Proposition \ref{c value}.
   \end{proof}

\begin{prop}\cite{JW2}\label{n}
    For $\lambda=(n)$,
    \begin{align}
        \chi^{(n)}(c_{\bmu})=\begin{cases}
            (-1)^{n+\sum_f\ell_f}\prod\limits_{f\in\Phi}q_f^{n(\mu(f))}, &\mbox{$\bmu(f)=(1^{\ell_f})$ for all $f\in\Phi$}\\
            0,  &\mbox{otherwise.}
        \end{cases}
    \end{align}
\end{prop}
\begin{proof}
    For $\lambda=(n)$, Proposition \ref{all} gives 
    \begin{align*}
        \mathcal C(z;\bw)=\prod_{f}\left[\prod_{i<j}A_{q_f^{-1}}(w_{f,j}/w_{f,i})\prod_{i=1}^{\ell_f}(1-(-z)^{|f|})w_{f,i} \right].
    \end{align*}
    The highest possible degree in $z$ is $\sum_f|f|\ell_f$, whereas $n=\sum_f|f||\bmu(f)|$. Thus the coefficient of $z^n$ vanishes unless $\bmu_i(f)=1$ for every $f,i$, this is,
    \begin{equation*}
        \bmu(f)=(1^{\ell_f}).
    \end{equation*}
    In this case, $\langle s_{(n)},Q_{\bmu}  \rangle=(-1)^{n+\sum_f \ell_f}$, hence we obtain 
    \begin{align}
        \chi^{(n)}(c_{\bmu})=(-1)^{n+\sum_f\ell_f}\prod_{f\in\Phi}q_f^{n(\mu(f))}.
    \end{align}
\end{proof}

\begin{lem}\label{coe Q}
    Let $\mu=(\mu_1,\ldots,\mu_\ell)$ be a partition. Then 
    \begin{align}
        [w_1^{\mu_1}\cdots w_l^{\mu_\ell}]\prod_{ i<j}A_{t}(w_j/w_i)\prod_{j=1}^\ell\dfrac{1}{1-w_j}=t^{n(\mu)}.
    \end{align}
\end{lem}
\begin{proof}
  The argument is essentially  the same as in Lemma \ref{coefficient}. The only difference is in the condition imposed on the exponents arising from the factors involving the last variable. In Lemma \ref{coefficient}, one must have $\sum_{i=1}^{\ell-1}r_i=\mu_\ell$. However, the additional factor $1/(1-w_\ell)$ can provide the remaining power, so it is enough to require $\sum_{i=1}^{\ell-1}r_i\leq \mu_\ell$.

  Apart from this change, the remainder of the induction is unchanged, and yields the desired coefficient $t^{n(\mu)}$.
\end{proof}

\begin{prop}\label{1}
    For $\la=(1^n)$, one has 
    \begin{equation}
        \chi^{(1^n)}(c_{\bmu})=1
    \end{equation}
    for every $\bmu\in\mathcal P_n^{\Phi}$. Hence $\chi^{(1^n)}$ is the trivial character of $G_n$.
\end{prop}
\begin{proof}
   The elementary symmetric functions in color $\phi_1$ satisfy
   \begin{align}\label{e;gen}
       \sum_{r\geq0}e_r(\phi_1)z^r=\exp\left(\sum_{k\geq1}\dfrac{(-1)^{k-1}}{k}p_k(\phi_1)z^k\right)=\prod_{f\in\Phi}H(f;z^{|f|})
   \end{align}
   where the last equality follows from \eqref{org2} and \eqref{dualS-H}. Since $s_{(1^n)}(\phi_1)=e_n(\phi_1)$, by formula \eqref{e;gen} and Proposition \ref{c value}, we have 
   \begin{align*}
       \chi^{(1^n)}(c_{\bmu})&=\left(\prod_{f\in\Phi}q_f^{n(\bmu(f))}\right)\left\langle e_n(\phi_1),\prod_{f\in\Phi}Q_{\bmu(f)}(f).1 \right\rangle\\
       &=\left(\prod_{f\in\Phi}q_f^{n(\bmu(f))}\right)[z^n\bw^{\bmu}]\prod_f\langle H(f;z^{|f|}), Q_{\bmu(f)}(f).1 \rangle
   \end{align*}
   Notice that $H^*(f;z^{|f|})Q(f;w)=(1-z^{|f|}w)^{-1}Q(f;w)H^*(f;z^{|f|})$, we have 
   \begin{align}
    \chi^{(1^n)}(c_{\bmu})=\left(\prod_{f\in\Phi}q_f^{n(\bmu(f))}\right)[z^n\bw^{\bmu}]\prod_{f\in\Phi}\left(\prod_{i<j}A_{q_f^{-1}}(w_{f,j}/w_{f,i})\prod_{j=1}^{\ell_f}\dfrac{1}{1-z^{|f|}w_{f,j}}\right)
   \end{align}
   For each $f$, the substitution $w_{f,j}\mapsto z^{|f|}w_{f,j}$ leaves the ratios $w_{f,j}/w_{f,i}$ unchanged and multiplies the target monomial by $z^{|f||\bmu(f)|}$. Since $\sum_n|f||\bmu(f)|=n$, extracting $[z^n\bw^{\bmu}]$ is equivalent to setting $z=1$ and extracting $[\bw^{\bmu}]$. Thus,
   \begin{align}
\chi^{(1^n)}c_{\bmu})=\prod_{f\in\Phi}q_f^{n(\bmu(f))}\left[\prod_{j=1}^{\ell_f}w_{f,j}^{\bmu_i(f)}\right]\left(\prod_{i<j}A_{q_f^{-1}}(w_{f,j}/w_{f,i})\prod_{j=1}^{\ell_f}\dfrac{1}{1-w_{f,j}}\right)
   \end{align}
   Applying the Lemma \ref{coe Q} with $t=q_f^{-1}$ and $\mu=\bmu(f)$, we obtain $\chi^{(1^n)}(c_{\bmu})=1$.

\end{proof}

\begin{rem}\label{S1}
    The preceding two propositions show that, under the characteristic map convention used here, 
    \begin{align*}
        \chi^{(n)}=\mathrm{St_{G_n}},\qquad \chi^{(1^n)}=1_{G_n}.
    \end{align*}
    Thus, in the present realization, the partition labeling is conjugate to the more common convention for unipotent characters, in which $(n)$ labels the trivial character and $(1^n)$ labels the Steinberg character. Equivalently, the Schur function label $\lambda$ used here corresponds to the usual unipotent label $\la'$. 

    This is also consistent with the degree formula, where the relevant power of $q$ is $q^{n(\la')}$ \cite[(5.3)]{JW}\cite[Chap. IV (6.7)]{Mac}. In particular,
    \begin{align*}
        \deg\chi^{(n)}=q^{\binom{n}{2}},\qquad \deg\chi^{(1^n)}=1.
    \end{align*}
\end{rem}

\begin{lem}\label{hook lem}
    Let $\rho=(\rho_1,\ldots,\rho_l)$ be a partition, and let $X,Y,t$ be indeterminates. Define
    \begin{equation}
        L_\rho(X,Y;t)=[w_1^{\rho_1}\cdots w_l^{\rho_l}]\prod_{1\leq i<j\leq \ell}A_{t}(w_{f,j}/w_{f,i})\prod_{i=1}^\ell\dfrac{1-Yw_i}{1-Xw_i}
    \end{equation}
    Then we have
    \begin{equation}\label{X,Y,t}
        L_\rho(X,Y;t)=t^{n(\rho)-\binom{\ell}{2}}X^{|\rho|-\ell}\prod_{j=0}^{\ell-1}(t^jX-Y)
    \end{equation}
\end{lem}
\begin{proof}
    The proof is parallel to those of Lemma \ref{coefficient} and Lemma \ref{coe Q}. One expand the factors
    $A(w_j/w_i)$ in nonnegative powers of $w_j/w_i$ and proceeds by induction on $\ell$. The only difference is the presence of the additional factor \[
    \prod_{i=1}^\ell\dfrac{1-Yw_i}{1-Xw_i},
    \] which modifies the contribution of the last variable at each inductive step. Instead of producing only a factor $1-t^{-j}$, as in Lemma \ref{coefficient}, the successive steps now contribute the factors $t^jX-Y$. Carrying out the same coefficient extraction and generating-function argument therefore gives the equation \eqref{X,Y,t}. We omit the routine details.
    
\end{proof}

\begin{prop}\label{hook}
    Let $\la=(k_1,1^{k_2})\vdash n$, and let $\bmu\in\mathcal P_n^{\Phi}$. For each $f\in\Phi$, let $\ell(\bmu(f))=\ell_f$, then 
    \begin{align}
        \chi^{(k_1,1^{k_2})}(c_{\bmu})=(-1)^{k_1+1}\sum_{\substack{0\leq r_f\leq \ell_f\\\sum_f|f|r_f<k_1}}(-1)^{\sum_fr_f}\prod_{f\in\Phi}q_f^{\binom{r_f}{2}}{\ell_f\brack r_f}_{q_f}.
    \end{align}
    where ${m\brack r}_t$ denotes the Gaussian binomial coefficient.
\end{prop}
\begin{proof}
    By Proposition \ref{all}, 
    \begin{align*}
         \chi^{(k_1,1^{k_2})}(c_{\bmu})=\left(\prod_{f\in\Phi}q_f^{n(\bmu(f))}\right)\left[z_1^{k_1}z_2\cdots z_{k_2+1}\prod_{f,i}w_{f,i}^{\bmu_i(f)}\right]C(\bz;\bw)
    \end{align*}
    Let $B(z)=\prod_{f}\prod_{i=1}^{l_f}(1-(-z)^{|f|}w_{f,i})$. Then the part involving the $z$-variable is 
    \[
    \prod_{1\leq i<j\leq {k_2+1}}\left(1-\dfrac{z_j}{z_i}\right)\prod_{i=1}^{k_2+1}B(z_i).
    \]
    Let $B(z)=\sum_{r\geq0}b_rz^r$, $1/B(z)=\sum_{r\geq0}c_rz^r$. Using the Vandermonde determinant $\prod_{i<j}(1-z_j/z_i)=\det(z_i^{i-j})_{1\leq i,j\leq k_2+1}$, one obtains
    \[
    [z_1^{k_1}z_2\cdots z_{k_2+1}]\prod_{i<j}\left(1-\dfrac{z_j}{z_i}\right)\prod_iB(z_i)=\det(b_{\la_i-i+j})=(-1)^{k_2}\sum_{j=0}^{k_2}b_{k_1+j}c_{k_2-j}.
    \]
    The last equality is due to the expansion of determinant. Hence
    \begin{equation}
         [z_1^{k_1}z_2\cdots z_{k_2+1}]\prod_{i<j}\left(1-\dfrac{z_j}{z_i}\right)\prod_iB(z_i)=(-1)^{k_2}[v^{k_1}u^{k_2}]\dfrac{B(v)}{B(u)}\dfrac{1}{1-u/v}.
    \end{equation}
    We now calculate the $w$-coefficients. Since
    \[
    \dfrac{B(v)}{B(u)}=\prod_{f}\prod_{i=1}^{l_f}\dfrac{1-(-v)^{|f|}w_{f,i}}{1-(-u)^{|f|}w_{f,i}}
    \]
    For a fixed $f\in\Phi$, we write $\rho=\bmu(f), X=(-u)^{|f|}, Y=(-v)^{|f|}$ and $t=q_f^{-1}$. The corresponding $w$-coefficient is exactly $L_\rho(X,Y;t)$. By Lemma \ref{hook lem}, it gives
    \begin{align*}
        q_f^{n(\rho)}L_\rho(X,Y;t)&=X^{|\rho|}\prod_{j=0}^{\ell_f-1}(1-q_f^jY/X)\\
                                  &=(-u)^{|f||\rho|}\prod_{j=0}^{\ell_f-1}(1-q_f^j(v/u)^{|f|})
    \end{align*}
    Multiplying these expressions over all $f\in\Phi$, we obtain 
    \begin{align}
         \chi^{(k_1,1^{k_2})}(c_{\bmu})=(-1)^{k_2}[v^{k_1}u^{k_2}]\dfrac{(-u)^n}{1-u/v}\prod_{f\in\Phi}\prod_{j=0}^{\ell_f-1}(1-q_f^j(v/u)^{|f|})
    \end{align}
    Let $x=v/u$. Since $n=k_1+k_2$ and $\dfrac{1}{1-x^{-1}}=\sum_{s\geq1}-x^s$, it follows that
    \begin{equation}
        \chi^{(k_1,1^{k_2})}(c_{\bmu})=(-1)^{k_1+1}[x^{k_1}]\left(\sum_{s\geq1}x^s\right)\prod_{f\in\Phi}\prod_{j=0}^{\ell_f-1}(1-q_f^jx^{|f|})
    \end{equation}
     Notice the $q_f$-binomial expansion
    \begin{equation}
        \prod_{j=0}^{\ell_f-1}(1-q_f^jx^{|f|})=\sum_{r_f=0}^{\ell_f}(-1)^{r_f}q_f^{\binom{r_f}{2}}{\ell_f\brack r_f}_{q_f}x^{|f|r_f}
    \end{equation}
     Hence the coefficient of $x^{k_1}$ is obtained precisely form those choices of $r_j$ satisfying $\sum_f|f|r_f<k_1$. Consequently,
     \[
     \chi^{(k_1,1^{k_2})}(c_{\bmu})=(-1)^{k_1+1}\sum_{\substack{0\leq r_f\leq \ell_f\\\sum_f|f|r_f<k_1}}(-1)^{\sum_fr_f}\prod_{f\in\Phi}q_f^{\binom{r_f}{2}}{\ell_f\brack r_f}_{q_f}
     \]
    which proves the result.
\end{proof}

\begin{lem}\label{two variable}
For $m\ge 0$, define
\begin{align}
    C_m(y,v;t)=[w_1\cdots w_m]\prod_{1\le i<j\le m}A_t(w_j/w_i)\prod_{i=1}^{m}(1-yw_i)(1-vw_i).
\end{align}
Then
\[C_m(y,v;t)=(-1)^m\sum_{r=0}^{m}{m\brack r}_t\,y^rv^{m-r},\]
\end{lem}
\begin{proof}
We proceed by induction on $m$. Clearly $C_0=1$ and $C_1=-(y+v)$. To obtain a recurrence for $C_m$, separate the factors involving the last variable $w_m$. For $m\geq2$, let
\[F_{m-1}=\prod_{1\le i<j\le m-1}A_t(w_j/w_i)\prod_{i=1}^{m-1}(1-yw_i)(1-vw_i).\]
The coefficient of $w_m$ is the remaining factors is 
\[[w_n]\left((1-yw_m)(1-vw_m)\prod_{i=1}^{m-1}A_t(w_m/w_i)\right)=-(y+v)=(t-1)\sum_{i=1}^{m-1}w_i^{-1}.\]
Let $D_i=[w_1\cdots w_{i-1}w_i^2w_{i+1}\cdots w_{m-1}]F_{m-1}$, it follows that
\begin{align}\label{CD}
    C_m=-(y+v)C_{m-1}+(t-1)\sum_{i=1}^{m-1}D_i.
\end{align}
The power $w_1^2$ must come from the term $yv\,w_1^2$, and after removing $w_1$ the remaining coefficient is $C_{m-2}$. Hence $D_1=yvC_{m-2}$.

To compute $D_i$, let $F_{m-1}=A_t(w_j/w_i)H$, where $H$ is invariant under interchanging the adjacent variables $w_i$ and $w_{i+1}$. Multiplying by $1-tw_{i+1}/w_i$ gives
\begin{align}\label{D}
    (1-tw_{i+1}/w_i)F_{m-1}=(1-w_{i+1}/w_i)H. 
\end{align}
The coefficient of $w_iw_{i+1}^2$ and $w_i^2w_{i+1}$ in $H$ are equal. Comparing the coefficients of $w_1\cdots w_iw_{i+1}^2\cdots w_{m-1}$ on both sides of \eqref{D} gives $D_{i+1}-tD_i=0$, thus $D_i=t^{i-1}yv\,C_{m-2}$. Therefore
\[\sum_{i=1}^{m-1}D_i=(1+t+\cdots+t^{m-2})yv\,C_{m-2}.\]
Combining with \eqref{CD} gives
\begin{align}
C_m=-(y+v)C_{m-1}-(1-t^{m-1})yvC_{m-2}.
\end{align}
The polynomial $H_m(y,v;t)=\sum_{r=0}^{m}{m\brack r}_t\,y^rv^{m-r}$ satisfies the Gaussian binomial recurrence
\[H_m=(y+v)H_{m-1}-(1-t^{m-1})yv\,H_{m-2},\quad\mbox{and}\;H_0=1,H_1=y+v.\]
Hence $C_m(y,v;t)=(-1)^m H_m(y,v;t)$, thus
\[C_m(y,v;t)=(-1)^m\sum_{r=0}^{m}{m\brack r}_t\,y^rv^{m-r}.
\]
This completes the proof.
\end{proof}

\begin{prop}\label{two row}
    Let $\la=(k_1,k_2)\vdash n$ and $\bmu\in\mathcal P_n^{\Phi}$. If $\bmu(f)$ contains a part greater than $2$ for some $f\in\Phi$, then 
    \begin{align}\label{two1}
        \chi^{(k_1,k_2)}(c_{\bmu})=0
    \end{align}
    Suppose that $\bmu(f)=(2^{i_f},1^{j_f})$ for all $f\in\Phi$ for some nonnegative integers $i_f,j_f$, we define $A=\sum_f|f|i_f$ and 
    \[ T_s=\sum_{{\substack{0\leq r_f\leq j_f\\\sum_f|f|r_f=s}}}\prod_{f\in\Phi} {j_f\brack r_f}_{q^{-1}_f},
    \] 
    where an empty sum is zero. Then
    \begin{align}\label{two2}
    \begin{split}
        \chi^{(k_1,k_2)}(c_{\bmu})=(-1)^{\sum_fj_f(|f|+1)}\left(\prod_{f}q_f^{i_f(i_f-1)+i_fj_f+\binom{j_f}{2}}\right)(T_{k_1-A}-T_{k_1+1-A})
    \end{split}
    \end{align}
\end{prop}
\begin{proof}
    By the general coefficient formula for unipotent characters,
    \begin{align*}
    \begin{split}
        \chi^{(k_1,k_2)}(c_{\bmu})=&\left(\prod_{f}q_f^{n(\bmu(f))}\right)\left[z_1^{k_1}z_2^{k_2}\prod_{f,j}w_{f,j}^{\bmu_j(f)}\right]\left(1-\dfrac{z_2}{z_1}\right)\\
        &\times\prod_f\left[\prod_{i<j}A_{q_f^{-1}}(w_j/w_i)\prod_{i=1}^2\prod_{j=1}^{\ell_f}(1-(-z_i)^{|f|}w_{f,j}) \right].
    \end{split}
    \end{align*}
    Since the variables belonging to different $f'$s are independent, we first calculate the contribution corresponding to a fixed $f$. Write $\mu=\bmu(f)=(\mu_1,\ldots,\mu_l)$, $t=q_f^{-1}$. Let $u=(-z_1)^{|f|}, v=(-z_2)^{|f|}$. We have to consider
    \begin{align}
        L_\mu(u,v)=[w_1^{\mu_1}\cdots w_l^{\mu_l}]\prod_{i<j}A_t(w_j/w_i)\prod_{i=1}^l(1-uw_i)(1-vw_i).
    \end{align}
    The ratio factors have non-positive powers of $w_1$, and $(1-uw_1)(1-vw_1)$ has degree $2$ in $w_1$. Therefore this coefficient vanishes if $\mu_1>2$, therefore $L_\mu(u,v)=0$ unless $\mu=(2^i,1^j)$ for some $i,j\geq0$, proving \eqref{two1}.


    We now assume $\mu=(2^i,1^j)$, 
    extracting $w_1^2$ forces the term $uvw_1^2$ and the constant term in all ratios involving $w_1$. The same argument successively removes the first $i$ variables. Lemma \ref{two variable} gives
    \begin{align*}
        L_{(2^i,1^j)}(u,v)=(uv)^iC_j(u,v;t)=(uv)^i(-1)^j\sum_{r=0}^j{j\brack r}_tu^rv^{j-r}.
    \end{align*}
    Thus
    \begin{align}
        L_{\bmu(f)}(z_1,z_2)=(-1)^{j_f(|f|+1)}z_1^{|f|i_f}z_2^{|f|(i_f+j_f)}\sum_{r_f=0}^{j_f}{j_f\brack r_f}_{q_f^{-1}}\left(\dfrac{z_1}{z_2}\right)^{|f|r_f}.
    \end{align}
    Let $A=\sum_f|f|i_f$ and $R=\sum_f|f|r_f$. Expanding the product over $f$ gives terms of the form
    \[
    (-1)^{\sum_fj_f(|f|+1)}\left(\prod_f{j_f\brack r_f}_{q_f^{-1}}\right)z_1^{A+R}z_2^{n-A-R}.
    \]
    The constant term of $1-z_2/z_1$ contributes to the coefficient of $z_1^{k_1}z_2^{k_2}$ when $A+R=k_1$. The term $-z_2/z_1$ lowers the exponent of $z_1$ by one and raises that of $z_2$ by one. It therefore contributes with a minus sign when $A+R=k_1+1$. This gives the difference of the two sums in \eqref{two2}. Finally, substituting $n((2^{i_f},1^{j_f}))=i_f(i_f-1)+i_fj_f+\binom{j_f}{2}$ gives the result.
\end{proof}

For a fixed $f\in\mathrm{supp}(\bmu)$, the mixed factors involving $w_{f,1}$ are
\[
\prod_{i=1}^\ell(1-(-z_i)^{|f|}w_{f,1})
\]
which have degree at most $\ell$ in $w_{f,1}$. One expand the factors $\prod A_{q_f^{-1}}(w_j/w_i)$, we know that the coefficient of $w_{f,1}^{\bmu_1(f)}$ vanishes whenever $\mu_1(f)>\ell$. Since $\bmu(f)$ is a partition, $\bmu_1(f)$ is its largest part. We therefore obtain the following corollary.

\begin{cor}\label{vanish}
    let $\la$ be a partition of $n$ with length $\ell$ and $\bmu\in\mathcal P_n^{\Phi}$. Then $\chi^{\la}(c_{\bmu})$ vanishes unless every part of $\bmu(f)$ is at most $\ell$ for all $f\in\Phi$.  
\end{cor}

For a partition $\la=(\la_1,\ldots,\la_\ell)$, we define an associated partition
\begin{align}
    \la^{[i]}=(\la_{i+1},\la_{i+2},\ldots,\la_\ell)
\end{align}

\begin{lem}\cite[Theorem 4.3, Theorem 4.5]{JW}\label{EQ}
Let $\mu=(\mu_1,\ldots,\mu_\ell)$ be a partition, and let $r\geq0$. Then
\begin{align}
    \sum_{{\substack{\epsilon_i\in\{0,1\}\\|\epsilon|=r}}}Q_{\mu-\epsilon}(f).1=\sum_{\alpha}V_{\mu/\alpha}(q_f^{-1})Q_\alpha(f).1
\end{align}
where the sum runs through all partitions $\alpha$ such that $\mu/\alpha$ is vertical $r$-strips, $|\epsilon|=\sum\epsilon_i$, and 
\begin{align*}
    V_{\mu/\alpha}(t)=\prod_{i\geq1}\begin{bmatrix} \mu_i'-\mu_{i+1}'\\ \mu_i'-\alpha_i'\end{bmatrix}_{t}
\end{align*}
\end{lem}

 \begin{thm}\label{MN}
     Let $\la=(\la_1,\ldots,\la_\ell)\vdash n$ and $\bmu\in\mathcal P_n^{\Phi}$. Then 
     \begin{align}
         \chi^{\la}(c_{\bmu})=(-1)^{\la_1}\sum_{\bnu\in\mathcal P_{n-\la_1}^{\Phi}}\left(\prod_{f\in\Phi}q_f^{n(\bmu(f))-n(\bnu(f))}C_{\bmu(f),\bnu(f)}^f\right)\chi^{\la^{[1]}}(c_{\bnu})
     \end{align}
     where 
     \begin{align}
         &C_{\mu,\nu}^f=\sum_{{\substack{\alpha\subseteq\mu,\alpha\subseteq\nu\\\mu/\alpha\;\mbox{vertical}}}}(-1)^{|\mu|-|\alpha|}q_f^{-|\nu|+|\alpha|}V_{\mu/\alpha}(q_f^{-1})\dfrac{b_\alpha(q_f^{-1})}{b_\nu(q_f^{-1})}\mathrm{sk}_{\nu/\alpha}(q_f^{-1}),\\
         &\mathrm{sk}_{\nu/\alpha}(t)=t^{\sum_{i\geq1}\binom{\nu_i'-\alpha_i'}{2}}\prod_{i\geq1}{\nu_i'-\alpha_{i+1}'\brack \nu_i'-\alpha_i'}_t.
     \end{align}
 \end{thm}
\begin{proof}
    Using the normal ordering calculation in Proposition \ref{rel:dual S_Q} and formula \eqref{dualS-H}, we obtain
    \begin{align*}
        S^*(\phi_1;z)&\prod_f\prod_{i=1}^{\ell_f}Q(f;w_{f,i}).1\\
         =&\left(\prod_{f}H(f;(-z)^{|f|})\right)\left(\prod_{f}\prod_{i=1}^{\ell_f}(1-w_{f,i})(-z)^{|f|}\right)\prod_f\prod_{i=1}^{\ell_f}Q(f;w_{f,i}).1
    \end{align*}
    Extracting $\bw^{\bmu}$ and applying Lemma \ref{EQ} to each color $f$ gives
    \begin{align}\label{eqa:SQ}
        S^*(\phi_1;z)Q_{\bmu}.1=\prod_{f}\left[H(f;Z_f)\sum_{{\substack{\alpha\subseteq\bmu(f)\\\bmu(f)/\alpha\;\mbox{vertical}}}}(-1)^{|\bmu(f)|-|\alpha|}Z_f^{|\alpha|-|\bmu(f)|}V_{\bmu(f)/\alpha}(q_f^{-1})Q_\alpha(f).1\right]
    \end{align}
    Here $Z_f=(-z)^{|f|}$. In a fixed color, the complete function Pieri formula \cite[Lemma 4.1]{Ki} gives
    \begin{align*}
       P_\alpha(f).1h_s(f)=\sum_{{\substack{\nu\supset\alpha\\|\nu|-|\alpha|=s}}}\mathrm{sk}_{\nu/\alpha}(q_f^{-1})P_v(f).1
   \end{align*}
   where $P_\alpha(f).1$ is the dual Hall-Littlewood function, therefore,
   \begin{align}\label{hQ}
         h_s(f)Q_\alpha(f).1=q_f^{-s}\sum_{{\substack{\nu\supseteq\alpha\\|\nu|-|\alpha|=s}}}\dfrac{b_\alpha(q_f^{-1})}{b_\nu(q_f^{-1})}\mathrm{sk}_{\nu/\alpha}(q_f^{-1})Q_v(f).1
     \end{align}
     The power of $Z_f$ in \eqref{eqa:SQ} is then $|\alpha|-|\bmu(f)|+s=|\nu|-|\bmu(f)|$. Thus, the equation \eqref{eqa:SQ} becomes
     \begin{align}\label{SQ all}
         S^*(\phi_1;z)Q_{\bmu}.1=\sum_{\bnu}\left(\prod_{f\in\Phi}C_{\bmu(f),\bnu(f)}^f\right)(-z)^{\|\bnu\|-n}Q_{\bnu}.
     \end{align}
     the coefficient of $z^{-\la_i}$ in \eqref{SQ all} is obtained exactly when $\|\bnu\|=n-\la_1$. Therefore
     \begin{align*}
         S_{\la_1}^*(\phi_1)Q_{\bmu}.1=(-1)^{\la_1}\sum_{\bnu\in\mathcal P_{n-\la_1}^{\Phi}}\left(\prod_{f\in\Phi}C_{\bmu(f),\bnu(f)}^f\right)Q_{\bnu}
     \end{align*}
     Finally, we obtain
     \begin{align*}
         \chi^{\la}(c_{\bmu})=(-1)^{\la_1}\sum_{\bnu\in\mathcal P_{n-\la_1}^{\Phi}}\left(\prod_{f\in\Phi}q_f^{n(\bmu(f))-n(\bnu(f))}C_{\bmu(f),\bnu(f)}^f\right)\chi^{\tbl^{[1]}}(c_{\bnu})
     \end{align*}
    which proves the theorem.
\end{proof}
    
\bigskip

\section{Branching rule of $\GL_n(\f_q)$}

The multiplication $\circ$ in Section 2.2 is given by parabolic induction. We now use its adjoint to describe Harish-Chandra restriction in terms of colored partitions.

Let $n_1,n_2$ be two positive integers with $n_1+n_2=n$, and use the notation $L_{n_1,n_2}$ and $U_{n_1,n_2}$ in Section \ref{Fock}. For a $\mathbb CG_n$-module $(\pi,V)$, the Harish-Chandra restriction to $L_{n_1,n_2}$ is 
\begin{align*}
    R_{n_1,n_2}V=V^{U_{n_1,n_2}}=\{v\in V\mid \pi(u)v=v\;\mbox{for all $u\in U_{n_1,n_2}$}\}.
\end{align*}
Since $L_{n_1,n_2}$ normalizes $U_{n_1,n_2}$, this space is an $L_{n_1,n_2}$-module. If $\chi$ is the character of $V$, then 
\begin{align}
    (R_{n_1,n_2}\chi)(\ell)=\dfrac{1}{|U_{n_1,n_2}|}\sum_{u\in U_{n_1,n_2}}\chi(\ell u),  \quad\ell\in L_{n_1,n_2}.
\end{align}
Indeed, averaging over $U_{n_1,n_2}$ gives an $L_{n_1,n_2}$-equivariant projection onto $V^{U_{n_1,n_2}}$. For $f\in R(G_{n_1})$ and $g\in R(G_{n_2})$. Frobenius reciprocity and  Proposition \ref{ch} give
\begin{align}\label{reciprocity}
    \begin{split}
        \langle R_{n_1,n_2}\chi,f\otimes g \rangle_{L_{n_1,n_2}}&=\langle \chi,f\circ g\rangle_{G_n}\\
                                                                &=\langle\ch(\chi),\ch(f)\ch(g) \rangle_{\mathcal F_G}
    \end{split}
\end{align}
Thus, for irreducible characters, the multiplicity on the left is the coefficient of $\ch(\chi)$ in the Schur expansion of $\ch(f)\ch(g)$.

Denote $\tmu\nearrow_{\phi}\tbl$ if $\tmu(\phi)\nearrow_\phi\tbl(\phi)$ and $\tmu(\varphi)=\tbl(\varphi)$ for every $\varphi\neq\phi$, where $\nearrow$ denotes the one-box relation in \eqref{nearrow}. By Theorem \ref{cus}, $\chi^{(1)(\phi)}$ is a cuspidal character of $G_{|\phi|}$.

\begin{thm}\label{branching}
    Let $\chi^{\tbl}$ be a noncuspidal irreducible character of $G_n$, and let $d$ be the smallest color size in the support of $\tbl$. Then 
    \begin{align}\label{res}
        R_{n-d,d}\chi^{\tbl}=\sum_{{\substack{\phi\in\mathrm{supp}(\tbl)\\|\phi|=d}}}\sum_{\tmu\nearrow_\phi\tbl}\chi^{\tmu}\otimes\chi^{(1)(\phi)}
    \end{align}
    In particular, this restriction is multiplicity-free. 
\end{thm}
\begin{proof}
Since $\chi^{\tbl}$ is noncuspidal, Theorem \ref{cus} gives $d<n$. By \eqref{reciprocity} of $\chi^{\tmu}\otimes\chi^{\tnu}$ is the coefficient of $S_{\tbl}.1$ in $(S_{\tmu}.1)(S_{\tnu}.1)$, with $\|\tmu\|=n-d$ and $|\tnu|=d$. A nonzero coefficient requires 
\[
|\tbl(\psi)|=|\tmu(\psi)|+|\tnu(\psi)|\qquad\mbox{for all}\;\psi\in\Phi^*.
\]
In particular, $\su(\tbl)\subseteq\su(\tmu)$. Every box of $\tnu$ has weight at least $d$, it forces $\tnu$ to be a single box of some color $\phi\in\su(\tbl)$ with $|\phi|=d$. Thus the second factor is $\chi^{(1)(\phi)}$. The corresponding product of Schur functions is
\[
s_{\tmu(\phi)}(\phi)s_{(1)}(\phi)\prod_{\psi\neq\phi}s_{\tmu(\psi)}(\psi).
\]
By orthogonality and the Pieri rule \eqref{nearrow}, the required coefficient is $1$ precisely when $\tmu\nearrow_{\phi}\tbl$, and is zero otherwise. Distinct colors give distinct second factors, so all constituents in \eqref{res} occur with multiplicity one.
\end{proof}

\begin{prop}
    Let $d=|\phi|$ and $\la\vdash m$, where $m\geq2$. For $n=dm$, one has 
    \begin{equation}\label{case1}
        R_{n-d,d}\chi^{\la(\phi)}=\sum_{\mu\nearrow\la}\chi^{\mu(\phi)}\otimes\chi^{(1)(\phi)}.
    \end{equation}
    In particular, this restriction is multiplicity-free.
\end{prop}


For the unipotent characters, $\phi=\phi_1$ and $|\phi_1|=1$. Thus \eqref{case1} specializes to $R_{n-1,1}\chi^{\la}=\sum_{\mu\nearrow\la}\chi^{\mu}\otimes 1_{G_1}$ for $n\geq2$.

\medskip

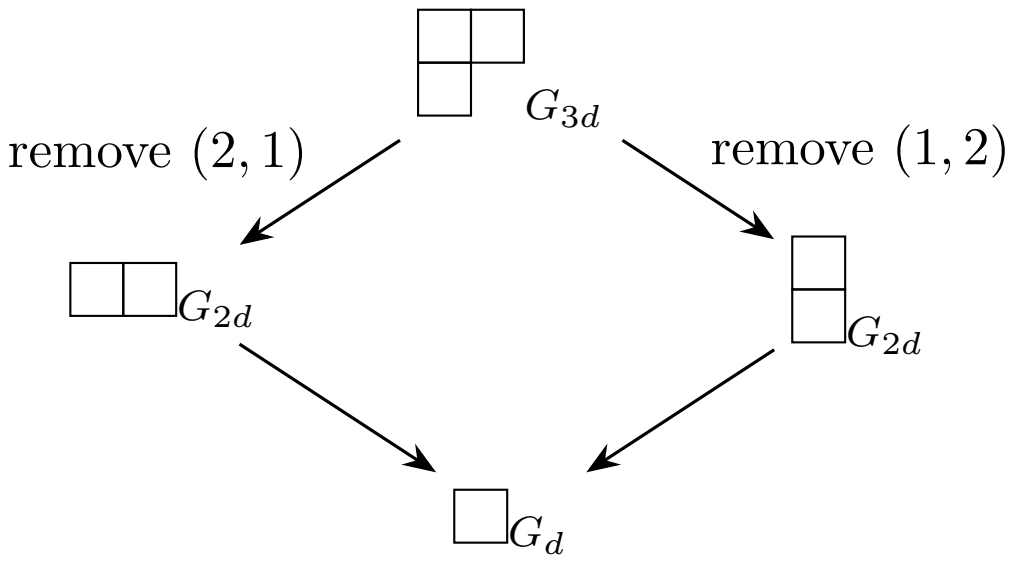
\begin{figure}[htbp]
\centering
\begin{tikzpicture}[
  x=1cm, y=1cm,
  >={Stealth[length=2.2mm]},
  branch/.style={->, semithick},
  vertex/.style={inner sep=3pt},
  edge label/.style={font=\small, fill=white, inner sep=2pt}
]

\newcommand{\HCYoung}[1]{%
  \vcenter{\hbox{%
    \begin{tikzpicture}[x=3.5mm,y=3.5mm,baseline=0pt]
      \foreach \rowlength [count=\row from 0] in {#1} {
        \foreach \col in {1,...,\rowlength} {
          \draw (\col-1,-\row) rectangle (\col,-\row-1);
        }
      }
    \end{tikzpicture}%
  }}%
}

\node[vertex] (top) at (0, 3.0)
  {$\HCYoung{2,1}_{G_{3d}}$};

\node[vertex] (left) at (-2.3, 1.5)
  {$\HCYoung{2}_{G_{2d}}$};

\node[vertex] (right) at (2.3, 1.5)
  {$\HCYoung{1,1}_{G_{2d}}$};

\node[vertex] (bottom) at (0, 0)
  {$\HCYoung{1}_{G_d}$};

\draw[branch] (top) -- node[edge label, above left] {remove $(2,1)$}
  (left);
\draw[branch] (top) -- node[edge label, above right] {remove $(1,2)$}
  (right);
\draw[branch] (left) -- (bottom);
\draw[branch] (right) -- (bottom);

\end{tikzpicture}
\caption{Harish--Chandra branching for the partition $(2,1)$ in a single color $\phi$, where $d=|\phi|$. The pair $(i,j)$ denotes the box in row $i$ and column $j$. The diagram records the first Levi factor; the separated factor at every edge is $\chi^{(1)(\phi)}$.}
\label{fig:hc-branching-21}
\end{figure}

We now iterate \eqref{res} on the first Levi factor. For a fixed color, the graph in \eqref{case1} is the Young branching graph for the symmetric groups, with each box assigned the weight $d=|\phi|$. Each edge separates off a cuspidal factor and retains an irreducible factor of $G_{n-d}$. Figure \ref{fig:hc-branching-21} illustrates the constrcution for the partition $(2,1)$ in a single color $\phi$.

Let $V$ be an irreducible $G_n$-module affording $\chi^{\tbl}$. For each color $\phi$, assign weight $|\phi|$ to every box in the Young diagram of $\tbl(\phi)$. Let $m_\phi=|\tbl(\phi)|$ and $m=\sum_\phi m_\phi$. List the weights of these $m$ boxes in nondecreasing order:
\[
d_1\leq d_2\leq\cdots\leq d_m,\qquad\sum_{i=1}^md_i=n.
\]
Let $n_0=n$ and $n_j=n-\sum_{i=1}^j d_i$. At step $j$, we apply the branching rule to the first factor $G_{n_{j-1}}$, removing a box of weight $d_j$, the smallest weight among the remaining boxes. Since every choice at this step removes the same weight, all branching paths pass through the same chain of standard Levi subgroups.
\[
L_0=G_n,\qquad L_j=G_{n_j}\times G_{d_j}\times\cdots\times G_{d_1}, \quad 1\leq j<m.
\]
The terminal Levi subgroup is $L=G_{d_m}\times\cdots\times G_{d_1}$. Let $U$ be the unipotent radical of the standard parabolic subgroup with Levi factor $L$.

A \emph{branching path} $\mathfrak{p}$ is a sequence of one-box removals
\begin{align}
    \tbl=\tbl^{(0)}\xrightarrow{\phi_1}\tbl^{(1)}\xrightarrow{\phi_2}\cdots\xrightarrow{\phi_{m-1}}\tbl^{(m-1)},
\end{align}
where $\phi_j$ is the color of the box removed at step $j$ and $\tbl^{(j)}\nearrow_{\phi_j}\tbl^{(j-1)}$ with $|\phi_j|=d_j$. For each color $\phi$, fix a cuspidal module $W_\phi$ affording $\chi^{(1)(\phi)}$. The terminal $L$-module attached to $\mathfrak{p}$ is the tensor product
\begin{align}
    W_{\mathfrak{p}}=W_{\phi_m}\otimes\cdots\otimes W_{\phi_1}.
\end{align}

\begin{thm}\label{GT}
The branching paths determine a direct sum decomposition of $L$-modules
\begin{equation}\label{eq:GT-path-decomposition}
V^U=\bigoplus_{\mathfrak{p}}V_{\mathfrak{p}}, \qquad V_{\mathfrak{p}}\cong W_{\mathfrak{p}}.
\end{equation}
For each irreducible terminal type $W$, the corresponding multiplicity space decomposes into lines:
\begin{equation}\label{eq:GT-multiplicity-space}
\operatorname{Hom}_L(W,V^U)=\bigoplus_{\mathfrak{p}:\,W_{\mathfrak{p}}\cong W}
\operatorname{Hom}_L(W,V_{\mathfrak{p}}).
\end{equation}
Choosing a nonzero vector in each line gives a branching path basis of this multiplicity space.

Furthermore, fix a basis $\mathcal{B}_\phi$ of each $W_\phi$ and choose a nonzero $L$-homomorphism $f_{\mathfrak{p}}\colon W_{\mathfrak{p}}\to V_{\mathfrak{p}}$ for each branching path $\mathfrak{p}$. Then
\begin{equation}\label{eq:GT-basis-invariants}
\left\{
f_{\mathfrak{p}}(b_m\otimes\cdots\otimes b_1)
\;\middle|\;
\begin{array}{l}
\mathfrak{p}\text{ is a branching path},\\
b_j\in\mathcal{B}_{\phi_j}\text{ for }1\le j\le m
\end{array}
\right\}
\end{equation}
is a basis of $V^U$.
\end{thm}

\begin{proof}
For $1\le j<m$, let $Q_j$ be the unipotent radical of the standard parabolic subgroup of $G_{n_{j-1}}$ with Levi factor $G_{n_j}\times G_{d_j}$. We regard $Q_j$ as a subgroup of the first factor of $L_{j-1}$. If $m=1$, then $U=\{1\}$ and the empty path gives the single summand $V\cong W_{\phi_1}$ in \eqref{eq:GT-path-decomposition}.

Suppose $m\ge2$. Start with $V$ as an irreducible module for $L_0=G_n$. At step $j$, a partial path has selected an irreducible $L_{j-1}$-summand whose first factor affords $\chi^{\tbl^{(j-1)}}$. Taking $Q_j$-fixed vectors affects only this first factor. Since $d_j$ is the smallest weight among the remaining boxes, the multiplicity-free branching rule \eqref{res} gives one irreducible $L_j$-summand for each possible removal of a box of weight $d_j$. We take this decomposition separately inside each summand selected at the preceding step. Thus different paths give distinct summands, even when their terminal $L$-modules are isomorphic.

Relative to the terminal block order $(d_m,\ldots,d_1)$, the group $Q_j$ contains the elementary upper block subgroups in block column $m-j+1$, one for each block to its left. As $j$ runs from $1$ to $m-1$, these subgroups generate $U$. A vector is therefore fixed by all the $Q_j$ if and only if it is fixed by $U$. Hence
\[
\bigl(\cdots((V^{Q_1})^{Q_2})\cdots\bigr)^{Q_{m-1}}=V^U.
\]
At the final step, the first factor corresponds to the remaining box of color $\phi_m$, and the other factors are the cuspidal modules separated off along the path. The terminal summand attached to $\mathfrak{p}$ is therefore isomorphic to $W_{\mathfrak{p}}$.
This proves \eqref{eq:GT-path-decomposition}.

Applying $\operatorname{Hom}_L(W,-)$ to \eqref{eq:GT-path-decomposition} gives \eqref{eq:GT-multiplicity-space}: by Schur's lemma, $\mathrm{Hom}_L(W,V_{\mathfrak{p}})$ is one-dimensional when $W_{\mathfrak{p}}\cong W$ and zero otherwise. The same lemma shows that every nonzero $f_{\mathfrak{p}}$ is an isomorphism. It sends the tensor product of the chosen cuspidal bases to a basis of $V_{\mathfrak{p}}$. Taking the union of these bases over all paths gives \eqref{eq:GT-basis-invariants}.
\end{proof}

In Figure \ref{fig:hc-branching-21}, the two paths pass through $(2)$ and $(1,1)$, respectively. Both have terminal type $W_\phi^{\otimes 3}$. Thus $\operatorname{Hom}_{G_d^3}(W_\phi^{\otimes 3},V^U)$ has dimension two. If $\dim W_\phi=r$, then $\dim V^U=2r^3$, since each path contributes one copy of $W_\phi^{\otimes 3}$.

More generally, let $W$ be an admissible terminal type, that is, $W\cong W_{\mathfrak{p}}$ for some branching path $\mathfrak{p}$. Its ordered tensor factors determine the color sequence $(\phi_1,\ldots,\phi_m)$. Once this sequence is fixed, the order of box removals within each color can be chosen independently. Regard the remaining box as the final removal. Within each color, number the boxes in reverse removal order, starting at~$1$. This gives a bijection between the removal orders for color $\phi$ and the standard Young tableaux of shape $\tbl(\phi)$. Writing $f^\rho$ for the number of standard Young tableaux of shape $\rho$, we obtain
\[
\dim\operatorname{Hom}_L(W,V^U)=\prod_{\phi\in\su(\tbl)}f^{\tbl(\phi)}.
\]

For each weight $d$ occurring in $\tbl$, put $M_d=\sum_{|\phi|=d}m_\phi$. The $M_d$ positions of weight $d$ can be filled with their colors in $M_d!/\prod_{|\phi|=d}m_\phi!$ ways. Each path contributes a terminal module of dimension $\prod_\phi(\dim W_\phi)^{m_\phi}$. It follows that
\[
\dim V^U=\left(\prod_d\frac{M_d!}{\prod_{|\phi|=d}m_\phi!}\right)\prod_{\phi\in\su(\tbl)}
f^{\tbl(\phi)}(\dim W_\phi)^{m_\phi}.
\]

In particular, for a unipotent character indexed by a partition $\lambda$, all cuspidal factors are trivial $G_1$-modules and $U$ is the upper unitriangular subgroup of $G_n$. The construction
gives a basis of $V^U$ indexed by the standard Young tableaux of shape $\lambda$, so $\dim V^U=f^\la$.

For general characters, the path lines in the multiplicity spaces are determined by the chosen Levi chain. The basis in \eqref{eq:GT-basis-invariants} also depends on the chosen bases of the cuspidal factors and on the choices of the maps $f_{\mathfrak{p}}$. It is a basis of the fixed space $V^U$, which may be a proper subspace of $V$.

\bigskip

\bigskip
\bibliographystyle{plain}

\end{document}